\documentclass{article}
\usepackage{amsmath}
\usepackage{amssymb}
\usepackage{amsthm}
\usepackage{aliascnt}
\usepackage{mathtools}
\usepackage[shortlabels]{enumitem}
\usepackage[T1]{fontenc}
\usepackage{lmodern}
\usepackage{geometry}
\usepackage[numbers,sort&compress]{natbib}
\bibpunct[, ]{[}{]}{,}{n}{,}{,}

\usepackage[hidelinks]{hyperref}
\usepackage[capitalize,nameinlink]{cleveref}

\theoremstyle{plain}
\newtheorem{theorem}{Theorem}[section]

\newaliascnt{lemma}{theorem}
\newtheorem{lemma}[lemma]{Lemma}
\aliascntresetthe{lemma}

\newaliascnt{corollary}{theorem}
\newtheorem{corollary}[corollary]{Corollary}
\aliascntresetthe{corollary}

\newaliascnt{proposition}{theorem}

\aliascntresetthe{proposition}

\theoremstyle{definition}
\newaliascnt{definition}{theorem}
\newtheorem{definition}[definition]{Definition}
\aliascntresetthe{definition}

\newaliascnt{example}{theorem}

\aliascntresetthe{example}

\newtheorem{assumption}{Assumption}

\theoremstyle{remark}
\newaliascnt{remark}{theorem}
\newtheorem{remark}[remark]{Remark}
\aliascntresetthe{remark}

\crefname{assumption}{Assumption}{Assumptions}
\crefname{remark}{Remark}{Remarks}
\crefname{example}{Example}{Examples}

\newcommand{\R}{\mathbb{R}}
\newcommand{\N}{\mathbb{N}}
\newcommand{\B}{\mathbb{B}}
\DeclareMathOperator{\dist}{dist}
\newcommand{\lev}{\mathcal{L}}
\DeclareMathOperator{\crit}{crit}

\title{Convergence Analysis for a Class of Nonmonotone Descent Methods in Nonconvex Optimization}
\author{
Pengjie Liu$^{\dagger}$,
Boris Mordukhovich$^{\ddagger}$,
Haonan Shen$^{\dagger}$\\[1em]
$^{\dagger}$School of Mathematics, China University of Mining and Technology,\\ Xuzhou 221116, China\\[0.3em]
$^{\ddagger}$Department of Mathematics and Institute for AI and Data Science,\\ Wayne State University, Detroit, Michigan, USA\\[0.3em]
{\small E-mails: \texttt{liupengjie2019@163.com}, \texttt{aa1086@wayne.edu}, \texttt{15905823189@163.com}}
}

\date{16 Dec. 2026}

\begin{document}

\maketitle

\begin{abstract}
In this paper, we investigate a class of nonmonotone descent methods employing the Grippo--Lampariello--Lucidi nonmonotone line search for minimizing a proper lower semicontinuous function without constraints. We extend the convergence analysis for monotone descent methods developed in \emph{Mathematics of Operations Research} (2026, DOI: 10.1287/moor.2024.0570) to the sequences generated by these nonmonotone methods. Under generalized metric subregularity and suitable assumptions, we show that the iterate sequence converges to a critical point at a superlinear rate. Under the Polyak--{\L}ojasiewicz--Kurdyka (PLK) condition, allowing general sufficient decrease and relative error conditions, we show that the iterate sequence converges superlinearly under a mild condition. When the PLK condition holds with an exponent, we establish convergence rates of the iterates of nonmonotone descent methods, including finite, superlinear, linear, and sublinear convergence. In particular, we obtain superlinear convergence whenever the exponent lies below a threshold determined by the powers of the functions in the sufficient decrease and relative error conditions. In contrast, existing analyses of nonmonotone descent methods under the PLK condition require a quadratic sufficient decrease condition and a linear relative error condition, and establish at most linear convergence.
\end{abstract}



\section{Introduction}\label{sec:intro}

In this paper, we consider the following unconstrained nonconvex and nonsmooth problem,
\begin{align}\label{eq:P}\tag{P}
\min_{x\in\R^n} f(x),
\end{align}
where $f:\R^n\to(-\infty,+\infty]$ is proper, lower semicontinuous, and bounded below. Rather than analyzing a particular method for \eqref{eq:P}, we study the sequences such methods generate. Let $\{(x_k,e_k)\}\subset\R^n\times\R_+$, where $\{x_k\}$ are the iterates and $e_k$ serves as a surrogate for the step $\|x_{k+1}-x_k\|$. We make the following assumption.

\begin{assumption}\label{ass:N}
	There exist an integer $m\ge0$, constants $b,c>0$, and a nondecreasing function $\beta:\R_+\to\R_+$ with $\beta(0)=0$ and $\beta(t)\to0$ as $t\downarrow0$ such that the sequence $\{(x_k,e_k)\}$ satisfies the following conditions.
	\begin{enumerate}[label=\textup{(A\arabic*)},start=1,leftmargin=*]
		\item \emph{Nonmonotone decrease:}
		$f(x_{k+1})\le\max_{[k-m]_+\le j\le k}f(x_j)$ for all $k\in\N$, where $[k-m]_+:=\max\{0,k-m\}$.
		\item \emph{Surrogate condition:} $\|x_{k+1}-x_k\|\le c\,e_k$ for all $k\in\N$, and $\lim_{k \to \infty} e_k = 0$.
		\item \emph{Relative error condition:} for all $k\in\N$, there exists $w_{k+1}\in\partial f(x_{k+1})$ such that $\|w_{k+1}\|\le b\,\beta(e_k)$, where $\partial f$ denotes the limiting subdifferential of $f$.
		\item \emph{Continuity condition:} $\limsup_{j\to\infty}f(x_{\ell(k_j)})\le f(\tilde x)$ for every convergent subsequence $x_{\ell(k_j)}\to\tilde x$, where $\ell(k)$ denotes the largest index $i\in\{[k-m]_+,\dots,k\}$ with $f(x_i)=\max_{[k-m]_+\le j\le k}f(x_j)$.
	\end{enumerate}
\end{assumption}
Condition (A1) only requires that the new objective value does not exceed the largest of the last $m+1$ values, which means it contains no decrease term. Conditions (A2) and (A3) hold for a wide range of methods. For instance, they hold with $e_k=\|x_{k+1}-x_k\|$ and $c=1$ in the following cases:
for proximal-type methods, $\beta(t)=t$ \citep{attouch2013convergence}; for cubic
regularized Newton methods with a Lipschitz continuous Hessian, $\beta(t)=t^2$
\citep{li2026generalized,yue2019quadratic}; and for high-order proximal-point methods
with a regularization of order $1+\alpha$, $\alpha>0$, $\beta(t)=t^{\alpha}$
\citep{ahookhosh2024high,nesterov2023inexact}. The surrogate $e_k$ is needed when the subgradient in (A3) cannot be bounded by the current step alone. For instance, for methods with momentum steps, it is bounded by the last two steps, and $e_k$ can be taken as their sum.

Many descent methods for \eqref{eq:P} generate iterates whose objective values, or the values of a potential function, decrease at every iteration \citep[see, e.g.,][]{attouch2013convergence,bolte2014proximal,nesterov2006cubic,yin2024partial}, typically through a sufficient decrease condition: $f(x_{k+1})+a\|x_{k+1}-x_k\|^2\le f(x_k)$ for $a>0$. For such monotone methods, convergence of the whole iterate sequence is well understood under the Polyak--{\L}ojasiewicz--Kurdyka (PLK) condition \citep{bento2025convergence}, also known as the Kurdyka--{\L}ojasiewicz property. \citet{attouch2009convergence,attouch2010proximal,attouch2013convergence,bolte2014proximal} showed that if, in addition, (A3) holds with $e_k=\|x_{k+1}-x_k\|$ and $\beta(t)=t$ and a continuity condition is satisfied, then every bounded iterate sequence converges to a critical point of $f$. See also \citet{aragon2025coderivative,khanh2025inexact,khanh2024inexact,khanh2026convergence,khanh2026new,jian2021qcqp} for applications of the PLK condition to inexact gradient, inexact proximal, semi-Newton, momentum, and sequential quadratic programming methods.

However, enforcing a decrease of the objective value at every iteration can slow down convergence, for instance when the iterates follow the bottom of a curved narrow valley. It may also destroy the good properties of methods that do not decrease the objective value at every iteration \citep{dai2002nonmonotone}, such as the Barzilai--Borwein gradient method. Since its step size does not guarantee a decrease of the objective value, a nonmonotone line search is needed to accept this step size as often as possible and retain the local properties of the method \citep{grippo2002nonmonotone,raydan1997barzilai}. Nonmonotone descent methods do not require a decrease at every iteration and thus alleviate these difficulties. Grippo et al. \cite{grippo1986nonmonotone} proposed the first nonmonotone line search for Newton's method, which we call the Grippo--Lampariello--Lucidi (GLL) nonmonotone line search, and it was later applied to truncated Newton methods \citep{grippo1989truncated}, gradient-type methods \citep{birgin2000nonmonotone,grippo2002nonmonotone,raydan1997barzilai}, and proximal gradient methods \citep{hager2011gradient,kanzow2022convergence,wright2009sparse}. These methods typically generate sequences satisfying $f(x_{k+1})+a\|x_{k+1}-x_k\|^2\le\max_{[k-m]_+\le j\le k}f(x_j)$ with $a>0$, which reduces to the sufficient decrease condition above for $m=0$.Without monotonicity, convergence of the whole iterate sequence is much harder to establish, and classical results assume finitely many stationary points \citep{grippo1986nonmonotone,grippo1989truncated}, strong convexity \citep{dai2002nonmonotone}, or convexity \citep{hager2011gradient,wright2009sparse}. Only recently did Qian et al. give a relatively complete convergence and rate analysis of the iterates under the PLK condition. \citet{qian2023convergence} applied the PLK inequality at the iterates attaining the maximum and proved linear or sublinear convergence under conditions on the objective values along the sequence, and \citet{qian2025gll} replaced these conditions by a gap condition that holds for prox-regular functions. \citet{liu2026convergence} obtained $(m+1)$-step superlinear convergence of the objective values under the H\"{o}lderian value proximity error bound condition, but their result for the iterates requires a further condition on the objective values. All these works assume a quadratic decrease term together with (A3) for $e_k=\|x_{k+1}-x_k\|$ and $\beta(t)=t$, and obtain rates over blocks of $m+1$ iterations. Moreover, the PLK analyses of \citet{qian2023convergence,qian2025gll} give at most linear convergence of the iterates.

Rates faster than linear can be obtained under generalized metric subregularity \citep{li2026generalized,zheng2016generalized}, which bounds an admissible function $\psi$ of the distance to a target set $\Xi$, such as the set of first-order or second-order stationary points, by the norm of a subgradient, that is, $\psi(\dist(x,\Xi))\le\gamma\dist(0,\partial f(x))$ for all $x$ near a point of $\Xi$. For monotone descent methods, Li et al. \cite{li2026generalized} developed an abstract convergence framework that allows a surrogate of the step as in (A2), a general relative-error function as in (A3), and a general decrease function. Under generalized metric subregularity, it yields superlinear and quadratic rates with explicit orders, such as the quadratic convergence of the cubic regularized Newton method, and it also treats the PLK condition with general decrease and relative-error functions. In \citet[Section~8]{li2026generalized}, extending this framework to nonmonotone numerical algorithms is mentioned as an important topic for future research.

These works leave two gaps. First, the analyses of nonmonotone descent methods under the PLK condition are restricted to a quadratic decrease term and a linear relative error. They therefore do not cover high-order methods such as the cubic regularized Newton method, and they give at most linear convergence of the iterates. Second, the framework of \citet{li2026generalized}, which yields such rates, requires the objective values to decrease at every iteration. In this paper, we address both gaps. We give a convergence analysis of the general nonmonotone sequences described by \cref{ass:N}, which include those generated by descent methods with the GLL nonmonotone line search, under generalized metric subregularity and under the PLK condition. Our main contributions are as follows.
\begin{itemize}
  \item Under generalized metric subregularity, we show that if the surrogates are bounded by a multiple of the distance to the target set and a growth condition relating the subregularity and the relative error holds, then the iterates converge at a one-step rate that can be superlinear. This analysis needs neither a sufficient decrease condition nor any condition on the objective values along the sequence. The constant of the rate is explicit and does not depend on the memory $m$. In particular, if generalized metric subregularity holds with exponent $p$ and the relative error function is $\beta(t)=t^s$ with $s>p$, the iterates converge superlinearly with Q-order at least $s/p$.
  \item When a sufficient decrease condition holds, we establish convergence of the iterates and their rates under the PLK condition. The decrease function $\varphi$ and the relative-error function $\beta$ are general and are related by a single condition. For $\varphi(t)=t^r$ and $\beta(t)=t^s$, this condition reads $r\le s+1$, so it covers proximal steps of every order. The PLK condition is required only at one accumulation point, and, as in \citet{qian2025gll}, the conditions on the objective values in \citet{qian2023convergence} are replaced by a gap condition. We formulate this condition for a general decrease function and show that it holds for prox-regular functions when $\varphi(t)=t^r$ with $r\le2$, and for proximal gradient steps. For a general desingularizing function, we obtain $(m+1)$-step R-superlinear convergence without bounding the surrogates by the steps or by the distance to the target set. For the PLK condition with exponent $\theta$, we obtain explicit superlinear, linear, and sublinear rates, together with finite termination for $\theta=0$. Even for a quadratic decrease and a linear relative error, where the analyses of \citet{qian2023convergence,qian2025gll} give at most linear convergence, we obtain $(m+1)$-step superlinear convergence of the iterates for the PLK exponent $\theta\in(0,\frac12)$.
\end{itemize}

The rest of the paper is organized as follows. \Cref{sec:pre} introduces the notation and recalls the PLK condition and generalized metric subregularity. \Cref{sec:conv} derives basic properties of the sequences described by \cref{ass:N} and then establishes convergence and rates under generalized metric subregularity in \cref{sec:main} and under the PLK condition in \cref{sec:KL}. \Cref{sec:conclusion} concludes the paper.

\section{Preliminaries}\label{sec:pre}

Throughout, $\N:=\{0,1,2,\dots\}$ and $\R_+:=[0,+\infty)$. We write $\|\cdot\|$ for the Euclidean norm and $\B(\bar x,\eta)$ for the open ball of radius $\eta$ centered at $\bar x$. For a set $\Xi\subset\R^n$, $\dist(x,\Xi):=\inf_{z\in\Xi}\|x-z\|$ denotes the distance from $x$ to $\Xi$, with $\dist(x,\emptyset):=+\infty$. For $t\in\R$, $\lev(t):=\{x\in\R^n\mid f(x)\le t\}$ is a sublevel set of $f$. The Mordukhovich/limiting subdifferential of $f$ at $x\in\operatorname{dom}f$ is denoted by $\partial f(x)$ \citep{mordukhovich2006variational,mordukhovich2024second}. Moreover, $\crit f:=\{x\mid 0\in\partial f(x)\}$ is the set of (limiting) critical points of $f$. Finally, $\Omega$ denotes the set of accumulation points of $\{x_k\}$.

Since the objective values of nonmonotone methods decrease only over blocks of iterations, we measure convergence rates over blocks. Let $\{u_k\}\subset\R_+$ converge to $0$, and let $N\ge1$ be an integer. We say that $\{u_k\}$ converges \emph{$N$-step Q-superlinearly} if $u_{k+N}/u_k\to0$, where $0/0$ is read as $0$, and \emph{with order $q>1$} if there is $C>0$ such that $u_{k+N}\le Cu_k^q$ for all large $k$. We say that $\{u_k\}$ converges \emph{$N$-step R-superlinearly} (\emph{with order $q>1$}) if there is a sequence $\{B_k\}\subset\R_+$ that converges $N$-step Q-superlinearly (with order $q$) and satisfies $u_k\le B_k$ for all large $k$.

\begin{definition}\label{def:adm}
A function $\psi:\R_+\to\R_+$ is admissible if $\psi(0)=0$ and, for every sequence $\{t_k\}\subset\R_+$, $\psi(t_k)\to0$ implies $t_k\to0$.
\end{definition}

For instance, every strictly increasing $\psi$ with $\psi(0)=0$, such as $\psi(t)=t^p$ with $p>0$, is admissible. For an admissible function $\psi$, we use the generalized inverse
\[
\psi^{-1}(y):=\sup\{r\ge0\mid\psi(r)\le y\}\in[0,+\infty],\qquad y\ge0.
\]
It is nondecreasing, and $\psi(r)\le y$ implies $r\le\psi^{-1}(y)$. Moreover, $\psi(r)>0$ for $r>0$, as the constant sequence $t_k=r$ shows, and hence $\psi^{-1}(0)=0$. If $\psi$ is a continuous bijection of $\R_+$, it is the usual inverse.

\begin{definition}[PLK condition \citep{attouch2010proximal,bento2025convergence}]\label{def:KL}
	Let $f:\R^n\to(-\infty,+\infty]$ be a proper lower semicontinuous function, and let $\vartheta:[0,\nu)\to\R_+$ with $\nu\in(0,+\infty]$ be a continuous concave function. We say that $f$ satisfies the \emph{PLK condition} at $\bar x$ with respect to $\vartheta$ if the following conditions hold:
	\begin{enumerate}[label=\textup{(\roman*)},leftmargin=*]
		\item $\vartheta(0)=0$ and $\vartheta$ is continuously differentiable on $(0,\nu)$;
		\item $\vartheta'(s)>0$ for all $s\in(0,\nu)$;
		\item there exists $\varepsilon>0$ such that
		\begin{equation}\label{eq:KLgen}
			\vartheta'\big(f(x)-f(\bar x)\big)\,\dist\big(0,\partial f(x)\big)\ge1
		\end{equation}
		for all $x\in\B(\bar x,\varepsilon)$ with $f(\bar x)<f(x)<f(\bar x)+\nu$.
	\end{enumerate}
\end{definition}

The function $\vartheta$ is called a desingularizing function. If in addition $\vartheta$ takes the form $\vartheta(t)=\kappa t^{1-\theta}$ for some $\kappa>0$ and $\theta\in[0,1)$, then we say that $f$ satisfies the PLK condition at $\bar x$ with the PLK exponent $\theta$.

\begin{definition}[Generalized metric subregularity \citep{li2026generalized}]\label{def:gmsr}
Let $\psi:\R_+\to\R_+$ be admissible, let $\Xi\subset\crit f$ be a target set, and let $\bar x\in\Xi$. The subdifferential $\partial f$ satisfies the \emph{generalized metric subregularity} property with respect to $(\psi,\Xi)$ at $\bar x$ if there exist $\gamma,\eta>0$ such that
\begin{equation}\label{eq:gmsr}
\psi\big(\dist(x,\Xi)\big)\le\gamma\,\dist\big(0,\partial f(x)\big), \ \forall \ x\in\B(\bar x,\eta).
\end{equation}
\end{definition}

If $\psi(t)=t^p$ for some $p>0$, we say that $\partial f$ satisfies generalized metric subregularity with exponent $p$. 

\section{Convergence analysis}\label{sec:conv}

In this section, we study sequences $\{(x_k,e_k)\}$ that satisfy \cref{ass:N}. After deriving their basic properties, we establish convergence and rates under generalized metric subregularity in \cref{sec:main} and under the PLK condition in \cref{sec:KL}.

From the definition of $\ell(k)$, we have that $\ell$ is nondecreasing: if $\ell(k+1)<\ell(k)$, then $[k+1-m]_+\le\ell(k+1)<\ell(k)\le k$, so both indices lie in the windows of $k$ and of $k+1$. Maximality in both windows gives $f(x_{\ell(k)})=f(x_{\ell(k+1)})$, so $f(x_{\ell(k)})$ is also the maximum over the window of $k+1$, and $\ell(k)>\ell(k+1)$ contradicts the choice of $\ell(k+1)$.

\begin{lemma}\label{lem:transfer}
Suppose that $\{x_k\}$ is bounded and satisfies \textup{(A4)}, and that $f(x_{\ell(k)})\to f^*\in\R$. Let $k_0\in\N$, and let $p_k,q_k\in\N$ for $k\ge k_0$ satisfy $p_k,q_k\to\infty$ and $\|x_{\ell(p_k)}-x_{q_k}\|\to0$. Then $f(x_{q_k})\to f^*$.
\end{lemma}

\begin{proof}{Proof.}
Since $q_k\to\infty$ and $f(x_{q_k})\le f(x_{\ell(q_k)})$, we have $\limsup_k f(x_{q_k})\le f^*$. It therefore suffices to show that every infinite set $K\subset\{k\in\N\mid k\ge k_0\}$ contains an infinite subset $K'$ with $\liminf_{k\in K'}f(x_{q_k})\ge f^*$. Since $p_k\to\infty$ and $\{x_k\}$ is bounded, there is an infinite $K'\subset K$ on which $k\mapsto p_k$ is strictly increasing and $x_{\ell(p_k)}\to\tilde x$. Then $\{x_{\ell(p_k)}\}_{k\in K'}$ is a convergent subsequence as in (A4), and $x_{q_k}\to\tilde x$ along $K'$ as well. By (A4) and the lower semicontinuity of $f$, $f^*=\lim_{k\in K'}f(x_{\ell(p_k)})\le f(\tilde x)\le\liminf_{k\in K'}f(x_{q_k})$.
\end{proof}

\begin{lemma}\label{lem:basic}
Let $\{(x_k,e_k)\}$ be a sequence satisfying \cref{ass:N}, and let $\lev(f(x_0))$ be bounded. Then the following hold.
\begin{enumerate}[label=\textup{(\roman*)}]
  \item $\{x_k\}$ is bounded and $\Omega$ is nonempty and compact.
  \item There is $f^*\in\R$ such that $f(x_{\ell(k)})\downarrow f^*$ and $f(x_k)\to f^*$.
  \item $f\equiv f^*$ on $\Omega$ and $\Omega\subset\crit f$. For every set $\Xi\supset\Omega$, $\dist(x_k,\Xi)\to0$.
\end{enumerate}
\end{lemma}

\begin{proof}{Proof.}
(i) The window of $k+1$ is contained in the window of $k$ together with $\{k+1\}$, and hence by (A1), 
\begin{equation}\label{eq:ellmono}
f(x_{\ell(k+1)})\le\max\{f(x_{\ell(k)}),f(x_{k+1})\}=f(x_{\ell(k)}).
\end{equation}
Thus $f(x_k)\le f(x_{\ell(k)})\le f(x_{\ell(0)})=f(x_0)$, i.e., $x_k\in\lev(f(x_0))$ for all $k$. Since $\lev(f(x_0))$ is bounded, $\{x_k\}$ is bounded as well. Consequently, $\Omega$ is nonempty and compact.

(ii) By \eqref{eq:ellmono}, $\{f(x_{\ell(k)})\}$ is nonincreasing, and it is bounded below because $f$ is. Hence $f(x_{\ell(k)})\downarrow f^*$ for some $f^*\in\R$. For every $k$, we have $\ell(k+m+1)\in\{k+1,\dots,k+m+1\}$, and hence, by (A2),
\begin{equation}\label{eq:toell}
\|x_k-x_{\ell(k+m+1)}\|\le\sum_{i=k}^{k+m}\|x_{i+1}-x_i\|\le c\sum_{i=k}^{k+m}e_i\to0,
\end{equation}
because $e_k\to0$. Thus \cref{lem:transfer} with $p_k=k+m+1$ and $q_k=k$ yields $f(x_k)\to f^*$.

(iii) Let $\tilde x\in\Omega$ and $x_{k_j}\to\tilde x$ with $k_j\ge1$. By (ii) and the lower semicontinuity of $f$, $f(\tilde x)\le\lim_j f(x_{k_j})=f^*$. By \eqref{eq:toell}, $x_{\ell(k_j+m+1)}\to\tilde x$, and (ii) and (A4) give $f^*=\lim_j f(x_{\ell(k_j+m+1)})\le f(\tilde x)$. Hence $f(x_{k_j})\to f(\tilde x)=f^*$. By (A3), $w_{k_j}\in\partial f(x_{k_j})$ and $\|w_{k_j}\|\le b\beta(e_{k_j-1})\to0$, because $e_k\to0$ and $\beta(t)\to0$ as $t\downarrow0$. Since $x_{k_j}\to\tilde x$ with $f(x_{k_j})\to f(\tilde x)$, the closedness of the graph of $\partial f$ under $f$-attentive convergence gives $0\in\partial f(\tilde x)$. As $\tilde x\in\Omega$ was arbitrary, $f\equiv f^*$ on $\Omega$ and $\Omega\subset\crit f$. Finally, if $\dist(x_k,\Omega)\not\to0$, some subsequence stays at distance at least $\varepsilon>0$ from $\Omega$ and, being bounded, has an accumulation point in $\Omega$, which is impossible. Hence $\dist(x_k,\Xi)\le\dist(x_k,\Omega)\to0$ for every $\Xi\supset\Omega$.
\end{proof}

\begin{remark}
Under a sufficient decrease condition with a quadratic decrease term, \citet[Lemma~2.2]{qian2023convergence} obtain the conclusions of \cref{lem:basic} under their conditions (2.1) $\liminf_{k} f(x_k)\ge\liminf_{k} f(x_{\ell(k)})$ and (2.2) $\limsup_{j} f(x_{k_j})\le f(\tilde x)$ for every convergent subsequence $x_{k_j}\to\tilde x$; \citet[Proposition~1]{qian2025gll} drop (2.1) and replace (2.2) by (A4), and our \cref{lem:basic} needs (A4) but no sufficient decrease.
\end{remark}

\subsection{Convergence under generalized metric subregularity}\label{sec:main}

In this subsection, we establish convergence of the iterates and their rates, which can be superlinear, under generalized metric subregularity.

\begin{theorem}[Convergence and rate under generalized metric subregularity]\label{thm:main}
Let $\{(x_k,e_k)\}$ be a sequence satisfying \cref{ass:N}, and let $\lev(f(x_0))$ be bounded. Let $\bar x \in \Omega$ be an accumulation point of $\{x_k\}$, and let $\Xi\subset\crit f$ be a set containing $\bar x$. Assume that:
\begin{enumerate}[label=\textup{(\alph*)}]
  \item $\psi:\R_+\to\R_+$ is admissible, and generalized metric subregularity holds at $\bar x$ with respect to $(\psi,\Xi)$, that is, there exist $\gamma,\eta>0$ such that $\psi\big(\dist(x,\Xi)\big)\le\gamma\,\dist\big(0,\partial f(x)\big)$ for all $x\in\B(\bar x,\eta)$;
  \item there exist $\lambda>0$ and $k_1\in\N$ such that $e_k\le\lambda\,\dist(x_k,\Xi)$ for all $k\ge k_1$;
  \item the function $\tau(t):=\psi^{-1}\big(\gamma b\,\beta(\lambda t)\big)\in[0,+\infty]$ satisfies $\limsup_{t\downarrow0}\tau(t)/t<1$.
\end{enumerate}
Let $\varrho\in(0,1)$ and $\delta>0$ be such that $\tau(t)\le\varrho t$ for all $t\in[0,\delta]$. Then $\sum_{k=0}^\infty e_k<\infty$ and $\sum_{k=0}^\infty\|x_{k+1}-x_k\|<\infty$, $\{x_k\}$ converges to $\bar x\in\crit f$, and there is $K\in\N$ such that for all $k\ge K$,
\begin{align}
&\dist(x_k,\Xi)\le\tau(\dist(x_{k-1},\Xi))\le\varrho\,\dist(x_{k-1},\Xi), \label{eq:srec}\\
&\dist(x_k,\Xi)\le\|x_k-\bar x\|\le\frac{c\lambda}{1-\varrho}\,\dist(x_k,\Xi), \label{eq:equiv}\\
&\|x_k-\bar x\|\le\frac{c\lambda}{1-\varrho}\,\tau\big(\|x_{k-1}-\bar x\|\big). \label{eq:rate}
\end{align}
\end{theorem}

\begin{proof}{Proof.}
By \cref{ass:N}, $e_k\to0$, and by \cref{lem:basic}(iii), $\bar x\in\Omega\subset\crit f$. Let $k\ge k_1+1$ with $x_k\in\B(\bar x,\eta)$. By (a), (A3), the monotonicity of $\beta$, and (b) at the index $k-1\ge k_1$,
\begin{align*}
\psi(\dist(x_k,\Xi))\le\gamma\,\dist(0,\partial f(x_k))\le\gamma\|w_k\|
\le\gamma b\,\beta(e_{k-1})\le\gamma b\,\beta(\lambda\dist(x_{k-1},\Xi)),
\end{align*}
and therefore, by the definition of $\psi^{-1}$,
\begin{equation}\label{eq:localrec}
\dist(x_k,\Xi)\le\psi^{-1}\big(\gamma b\,\beta(\lambda\dist(x_{k-1},\Xi))\big)=\tau(\dist(x_{k-1},\Xi)).
\end{equation}

Next, we show that the sequence $\{x_k\}$ stays in the ball $\B(\bar x,\eta)$ from some index on. Let $\varepsilon:=\min\{\delta,(1-\varrho)\eta/(2c\lambda)\}$. Since $\bar x$ is an accumulation point and $e_k\to0$, there is $K\ge k_1+1$ such that $\|x_K-\bar x\|<\eta/2$ and $\|x_K-\bar x\|+c\,e_{K-1}\le\varepsilon$.
As $\bar x\in\Xi$, this gives $\dist(x_{K-1},\Xi)\le\|x_{K-1}-\bar x\|\le\|x_K-\bar x\|+c\,e_{K-1}\le\varepsilon$. We prove by induction on $N\ge K$ that, for $K\le k\le N$, 
\[
x_k\in\B(\bar x,\eta)\quad\text{and}\quad\dist(x_k,\Xi)\le\varrho^{\,k-K+1}\dist(x_{K-1},\Xi).
\]
For $N=K$, \eqref{eq:localrec} applies since $x_K\in\B(\bar x,\eta/2)$, and $\dist(x_K,\Xi)\le\tau(\dist(x_{K-1},\Xi))\le\varrho\dist(x_{K-1},\Xi)$ because $\dist(x_{K-1},\Xi)\le\delta$. Assume the statement for some $N\ge K$. By (A2), (b), and the induction hypothesis,
\begin{align*}
\|x_{N+1}-x_K\|&\le\sum_{k=K}^{N}\|x_{k+1}-x_k\|\le c\lambda\sum_{k=K}^{N}\dist(x_k,\Xi)\\
&\le c\lambda\,\dist(x_{K-1},\Xi)\sum_{i\ge1}\varrho^{\,i}\le\frac{c\lambda\,\dist(x_{K-1},\Xi)}{1-\varrho}\le\frac{\eta}{2}.
\end{align*}
Together with $\|x_K-\bar x\|<\eta/2$, this gives $x_{N+1}\in\B(\bar x,\eta)$. Then \eqref{eq:localrec} yields $\dist(x_{N+1},\Xi)\le\tau(\dist(x_N,\Xi))$, and since $\dist(x_N,\Xi)\le\dist(x_{K-1},\Xi)\le\delta$, we get $\dist(x_{N+1},\Xi)\le\varrho\dist(x_N,\Xi)\le\varrho^{\,N+2-K}\dist(x_{K-1},\Xi)$.
Consequently, for all $k\ge K$ we have $x_k\in\B(\bar x,\eta)$ and $\dist(x_{k-1},\Xi)\le\dist(x_{K-1},\Xi)\le\delta$, so \eqref{eq:localrec} and the choice of $\delta$ give \eqref{eq:srec} for all $k\ge K$. Moreover, by (b) and (A2),
\[
\sum_{k\ge K}\|x_{k+1}-x_k\|\le c\sum_{k\ge K}e_k\le c\lambda\sum_{k\ge K}\dist(x_k,\Xi)<\infty .
\]
Hence $\{x_k\}$ is a Cauchy sequence, and its limit is its accumulation point $\bar x$.

Finally, we prove \eqref{eq:equiv} and \eqref{eq:rate}. Let $k\ge K$. Iterating \eqref{eq:srec} gives $\dist(x_i,\Xi)\le\varrho^{\,i-k}\dist(x_k,\Xi)$ for $i\ge k$, so
\[
\|x_k-\bar x\|\le\sum_{i\ge k}\|x_{i+1}-x_i\|\le c\lambda\sum_{i\ge k}\dist(x_i,\Xi)\le\frac{c\lambda}{1-\varrho}\,\dist(x_k,\Xi) .
\]
The left inequality in \eqref{eq:equiv} holds because $\bar x\in\Xi$. Since $\psi^{-1}$ and $\beta$ are nondecreasing, so is $\tau$. As $\dist(x_{k-1},\Xi)\le\|x_{k-1}-\bar x\|$, \eqref{eq:srec} gives
\[
\|x_k-\bar x\|\le\frac{c\lambda}{1-\varrho}\,\tau(\dist(x_{k-1},\Xi))\le\frac{c\lambda}{1-\varrho}\,\tau\big(\|x_{k-1}-\bar x\|\big),
\]
which is \eqref{eq:rate}.
\end{proof}

\begin{remark}\label{rem:main}
The numbers $\varrho$ and $\delta$ in \cref{thm:main} exist by (c): choose $\varrho$ strictly between $\limsup_{t\downarrow0}\tau(t)/t$ and $1$, and note that $\tau(0)=\psi^{-1}(0)=0$. In \cref{thm:main}, no sufficient decrease condition is needed, only $e_k\to0$; for methods with sufficient decrease, $e_k\to0$ holds automatically (\cref{lem:SD}). The target set $\Xi$ can be, for instance, $\Omega$ or $\crit f$, since $\bar x\in\Omega\subset\crit f$ by \cref{lem:basic}(iii). Compared with \citet[Theorem~3]{li2026generalized}, \cref{thm:main} needs only a set $\Xi$ with $\bar x\in\Xi\subset\crit f$ rather than a closed set $\Xi$ with $\Omega\subset\Xi\subset\crit f$. By \eqref{eq:equiv}, $\dist(x_k,\Xi)$ and $\|x_k-\bar x\|$ are of the same order, and \eqref{eq:rate} gives the rate $\|x_k-\bar x\|=O(\tau(\|x_{k-1}-\bar x\|))$ with the explicit constant $c\lambda/(1-\varrho)$. This constant depends only on $c$, $\lambda$, and $\tau$, that is, on $c,\lambda,b,\gamma,\psi,\beta$, and it is independent of the memory $m$.
\end{remark}

For power functions, condition (c) and the rate in \cref{thm:main} become explicit. If $\psi(t)=t^p$ and $\beta(t)=t^s$ with $p,s>0$, then $\tau$ is a constant multiple of $t^{s/p}$. If $s>p$, then $\tau(t)/t\to0$ as $t\downarrow0$, so (c) holds with any $\varrho\in(0,1)$, and \eqref{eq:rate} gives a Q-order $s/p$. If $s=p$, then $\tau$ is linear, and \eqref{eq:srec} and \eqref{eq:equiv} give linear rates. We therefore omit the proof of the following corollary.

\begin{corollary}\label{cor:exp}
In the setting of \cref{thm:main}, let $\psi(t)=t^p$ and $\beta(t)=t^s$ with $p,s>0$, so that $\tau(t)=(\gamma b\lambda^s)^{1/p}t^{s/p}$. Then the following hold.
\begin{enumerate}[label=\textup{(\roman*)}]
  \item If $s>p$, then $\{x_k\}$ converges to $\bar x$ with Q-order at least $s/p$: for every $\varrho\in(0,1)$ and all sufficiently large $k$,
  \[
  \|x_k-\bar x\|\le\frac{c\lambda}{1-\varrho}(\gamma b\lambda^s)^{1/p}\|x_{k-1}-\bar x\|^{s/p}.
  \]
  \item If $s=p$ and $\varrho_0:=(\gamma b\lambda^s)^{1/p}<1$, then $\{\dist(x_k,\Xi)\}$ converges Q-linearly with factor $\varrho_0$, and $\{x_k\}$ converges R-linearly to $\bar x$.
\end{enumerate}
\end{corollary}

\subsection{Convergence under the PLK condition}\label{sec:KL}

In this subsection, we establish convergence of the iterates and their rates under the PLK condition. Unlike in \cref{sec:main}, we control the steps through the objective values, which requires a sufficient decrease condition but not condition~(b) of \cref{thm:main}.

\begin{assumption}\label{ass:SD}
The function $f$ is as in \eqref{eq:P}, and conditions \textup{(A2)--(A4)} hold with constants $b,c>0$ and a function $\beta$ as in \cref{ass:N}, except that $e_k\to0$ is not required in \textup{(A2)}. Moreover, there are a constant $a>0$, an admissible function $\varphi$, and a memory $m\in\N$ such that
\begin{align}\label{eq:SD}\tag{A1$'$}
f(x_{k+1})+a\,\varphi(e_k)\le\max_{[k-m]_+\le j\le k}f(x_j), \ \forall \  k\in\N .
\end{align}
\end{assumption}
 
Since $a\varphi(e_k)\ge0$, condition \eqref{eq:SD} implies (A1) with the same $m$. 
\Cref{ass:SD} does not require $e_k\to0$, because \cref{lem:SD} below shows that this follows from \eqref{eq:SD} when $\lev(f(x_0))$ is bounded.

\begin{lemma}\label{lem:SD}
Let $\{(x_k,e_k)\}$ be a sequence satisfying \cref{ass:SD}, and let $\lev(f(x_0))$ be bounded. Then $e_k\to0$. Consequently, $\{(x_k,e_k)\}$ satisfies \cref{ass:N}, and \cref{lem:basic} and the results of \cref{sec:main} apply.
\end{lemma}

\begin{proof}{Proof.}
Since \eqref{eq:SD} implies (A1), the proof of \cref{lem:basic} shows, without using $e_k\to0$, that $\{x_k\}$ is bounded and that $f(x_{\ell(k)})\downarrow f^*\in\R$. For $j\in\{1,\dots,m+1\}$ and $k\ge2m+2$ we have $\ell(k)-j\ge k-2m-1\ge1$. We show by induction on $j=1,\dots,m+1$ that
\[
\text{(a$_j$)}\ \lim_{k\to\infty}e_{\ell(k)-j}=0
\ \  \text{and} \ \ 
\text{(b$_j$)}\ \lim_{k\to\infty}f(x_{\ell(k)-j})=f^*.
\]
Statement (b$_0$), that is $f(x_{\ell(k)})\to f^*$, holds. Let $1\le j\le m+1$, and assume that (b$_{j-1}$) holds and that (a$_i$) holds for $1\le i<j$. Condition \eqref{eq:SD} at the index $\ell(k)-j\ge k-2m-1$ and the monotonicity of $\ell$ and of $\{f(x_{\ell(k)})\}$ give
\begin{align*}
a\varphi(e_{\ell(k)-j})\le f(x_{\ell(\ell(k)-j)})-f(x_{\ell(k)-j+1})
\le f(x_{\ell(k-2m-1)})-f(x_{\ell(k)-j+1})\to f^*-f^*=0 .
\end{align*}
Since $\varphi$ is admissible, (a$_j$) follows. By (A2) and (a$_1$),\dots,(a$_j$), $\|x_{\ell(k)}-x_{\ell(k)-j}\|\le c\sum_{i=1}^{j}e_{\ell(k)-i}\to0$, and \cref{lem:transfer} with $p_k=k$ and $q_k=\ell(k)-j$ yields (b$_j$). Finally, let $k\ge m$. Since $\ell(k+m+1)\in\{k+1,\dots,k+m+1\}$, we can write $k=\ell(k+m+1)-j_k$ with $j_k\in\{1,\dots,m+1\}$, and $\ell(k+m+1)-j\ge k-m\ge0$ for all $j\in\{1,\dots,m+1\}$. Hence $e_k\le\max_{1\le j\le m+1}e_{\ell(k+m+1)-j}\to0$ by (a$_j$).
\end{proof}

The PLK inequality \eqref{eq:KLgen} can be applied only at points whose objective values exceed the limit $f^*$. In the nonmonotone case, the objective value of an iterate may lie below $f^*$, and only the largest values $f(x_{\ell(k)})$ are guaranteed to decrease to $f^*$. Moreover, \eqref{eq:SD} compares $f(x_{k+1})$ with the largest value $f(x_{\ell(k)})$ rather than with $f(x_k)$. We therefore apply the PLK inequality only at the iterates $x_{\ell(k)}$, as in \citet{qian2023convergence,qian2025gll}. The steps $e_{i-1}$ with $\ell(k-1)<i<\ell(k)$ are then controlled by a condition on the gaps $f(x_{\ell(k)})-f(x_i)$, as in \citet{qian2025gll}. Since the PLK inequality requires $f(x_{\ell(k)})>f^*$, we first treat the case where $f(x_{\ell(k)})=f^*$ for some $k$.

\begin{lemma}\label{lem:const}
Let $\{(x_k,e_k)\}$ be a sequence satisfying \cref{ass:SD}, let $\lev(f(x_0))$ be bounded, and let $f^*$ be as in \cref{lem:basic}. If $f(x_{\ell(k_0)})=f^*$ for some $k_0\in\N$, then $x_k=x_{k_0}$ for all $k\ge k_0$.
\end{lemma}

\begin{proof}{Proof.}
Since $f(x_{\ell(k)})\downarrow f^*$, we have $f(x_{\ell(k)})=f^*$ for all $k\ge k_0$. Let $j\ge k_0+1$ with $f(x_j)=f^*$. Condition \eqref{eq:SD} at the index $j-1$ gives $f^*+a\varphi(e_{j-1})\le f(x_{\ell(j-1)})=f^*$, so $\varphi(e_{j-1})=0$. As $\varphi$ is admissible, $e_{j-1}=0$, and $x_j=x_{j-1}$ by (A2). In particular $f(x_{j-1})=f^*$, and repeating the argument gives $x_{k_0}=x_{k_0+1}=\dots=x_j$. For every $k\ge k_0+m+1$ the index $j=\ell(k)\ge k_0+1$ satisfies $f(x_j)=f^*$, so such indices $j$ are arbitrarily large, and the claim follows.
\end{proof}

Throughout the rest of this subsection, \cref{ass:SD} holds, and the function $\varphi$ in \eqref{eq:SD} is convex and strictly increasing. Then $\varphi$ is continuous, $\varphi(t)\to\infty$ as $t\to\infty$, and its inverse $\varphi^{-1}:\R_+\to\R_+$ is concave and satisfies $\varphi^{-1}(0)=0$. Hence $\varphi^{-1}$ is subadditive, and $\varphi^{-1}(ty)\le t\varphi^{-1}(y)$ for $t\ge1$ and $y\ge0$.

For $k\ge m+1$ and $\ell(k-1)<i<\ell(k)$, condition \eqref{eq:SD} at the index $i-1$ bounds $a\varphi(e_{i-1})$ by the decrease $f(x_{\ell(k-m-1)})-f(x_{\ell(k)})$ of the largest values plus the gap $f(x_{\ell(k)})-f(x_i)$, and the PLK inequality controls only the decrease. The \emph{gap condition} bounds the gaps by the surrogates $e_i,\dots,e_{\ell(k)-1}$ of the steps from $x_i$ to $x_{\ell(k)}$: there are $\kappa_0\ge0$ and $\hat k\in\N$ such that
\begin{align}\label{eq:N4}\tag{A5}
\begin{gathered}
\varphi^{-1}\Big(\frac{f(x_{\ell(k)})-f(x_i)}{a}\Big)\le\kappa_0\sum_{t=i}^{\ell(k)-1}e_t, \ \forall \ k\ge\hat k\text{ and }\ell(k-1)<i<\ell(k).
\end{gathered}
\end{align}
The argument of $\varphi^{-1}$ is nonnegative: such $i$ satisfy $k-m\le i<\ell(k)\le k$, so $f(x_i)\le f(x_{\ell(k)})$ by the definition of $\ell(k)$. 

\begin{lemma}[Sufficient conditions for \eqref{eq:N4}]\label{lem:N4}
Let $\{(x_k,e_k)\}$ be a sequence satisfying \cref{ass:SD} with $\varphi$ convex and strictly increasing, and let $\lev(f(x_0))$ be bounded. Each of the following conditions implies \eqref{eq:N4}.
\begin{enumerate}[label=\textup{(\alph*)}]
\item \emph{Bounded increase}: there are $\kappa>0$ and $t_0\in\N$ such that $f(x_{t+1})-f(x_t)\le\kappa\,\varphi(e_t)$ for all $t\ge t_0$.
\item $f$ is prox-regular at every $\tilde x\in\Omega$ for $0$ \citep[Definition~13.27]{rockafellar1998variational}, and there are $C,t_1>0$ such that $u\,\beta(u)\le C\varphi(u)$ and $u^2\le C\varphi(u)$ for all $u\in[0,t_1]$.
\end{enumerate}
\end{lemma}

\begin{proof}{Proof.}
Let $k$ be large, let $\ell(k-1)<i<\ell(k)$, and let $\Sigma:=\sum_{t=i}^{\ell(k)-1}e_t$. By (A2), $\|x_{\ell(k)}-x_i\|\le c\Sigma$; moreover, $e_{\ell(k)-1}\le\Sigma$. It suffices to show that $f(x_{\ell(k)})-f(x_i)\le\kappa'\varphi(\Sigma)$ for some $\kappa'>0$ and all large $k$, because then
\[
\varphi^{-1}\Big(\frac{f(x_{\ell(k)})-f(x_i)}{a}\Big)\le\varphi^{-1}\Big(\frac{\kappa'}{a}\varphi(\Sigma)\Big)\le\max\Big\{1,\frac{\kappa'}a\Big\}\Sigma .
\]

(a) A convex function $\varphi$ with $\varphi(0)=0$ is superadditive on $\R_+$. Since $i\ge k-m\ge t_0$ for large $k$,
\[
f(x_{\ell(k)})-f(x_i)=\sum_{t=i}^{\ell(k)-1}\big(f(x_{t+1})-f(x_t)\big)\le\kappa\sum_{t=i}^{\ell(k)-1}\varphi(e_t)\le\kappa\,\varphi(\Sigma).
\]

(b) For each $\tilde x\in\Omega$ there are $\varepsilon_{\tilde x},\rho_{\tilde x}>0$ such that $f(x')\ge f(x)+\langle v,x'-x\rangle-\frac{\rho_{\tilde x}}2\|x'-x\|^2$ for all $x'\in\B(\tilde x,\varepsilon_{\tilde x})$, whenever $v\in\partial f(x)$, $\|x-\tilde x\|<\varepsilon_{\tilde x}$, $\|v\|<\varepsilon_{\tilde x}$, and $f(x)<f(\tilde x)+\varepsilon_{\tilde x}$. By compactness, $\Omega\subset\bigcup_{j=1}^J\B(\hat x_j,\varepsilon_j/2)$ with $\hat x_j\in\Omega$ and $\varepsilon_j:=\varepsilon_{\hat x_j}$. Let $\varepsilon':=\min_j\varepsilon_j$ and $\rho:=\max_j\rho_{\hat x_j}$. By \cref{lem:SD,lem:basic}, for all large $k$ we have $\dist(x_{\ell(k)},\Omega)<\varepsilon'/4$, $\|w_{\ell(k)}\|\le b\,\beta(e_{\ell(k)-1})<\varepsilon'$, $f(x_{\ell(k)})<f^*+\varepsilon'$, $\Sigma\le t_1$, and $\|x_{\ell(k)}-x_i\|\le c\Sigma<\varepsilon'/4$. Pick $\tilde x\in\Omega$ with $\|x_{\ell(k)}-\tilde x\|<\varepsilon'/4$ and $j$ with $\tilde x\in\B(\hat x_j,\varepsilon_j/2)$. Then $x_{\ell(k)},x_i\in\B(\hat x_j,\varepsilon_j)$ and $f(\hat x_j)=f^*$. The prox-regularity inequality at $\hat x_j$ with $x=x_{\ell(k)}$, $v=w_{\ell(k)}$, and $x'=x_i$, together with $\beta(e_{\ell(k)-1})\le\beta(\Sigma)$, gives
\begin{align*}
f(x_{\ell(k)})-f(x_i)&\le\|w_{\ell(k)}\|\,\|x_{\ell(k)}-x_i\|+\frac\rho2\|x_{\ell(k)}-x_i\|^2\\
&\le bc\,\beta(\Sigma)\Sigma+\frac{\rho c^2}2\Sigma^2\le C\Big(bc+\frac{\rho c^2}2\Big)\varphi(\Sigma).\qedhere
\end{align*}
\end{proof}

\begin{remark}\label{rem:N4}
Condition (a) requires no regularity of $f$. For instance, if $f=g+h$, where $\nabla g$ is $L$-Lipschitz continuous and $h$ is proper and lower semicontinuous, then proximal gradient steps $x_{t+1}\in\operatorname{prox}_{\gamma_th}(x_t-\gamma_t\nabla g(x_t))$ with arbitrary $\gamma_t>0$ satisfy (a) with $\varphi(t)=t^2$, $e_t=\|x_{t+1}-x_t\|$, and $\kappa=L/2$, by the definition of the proximal mapping and the descent lemma. In (b), the prox-regularity holds, for instance, if $f$ is weakly convex. For $\varphi(t)=t^r$ and $\beta(t)=t^s$, the two growth conditions in (b) hold if and only if $r\le\min\{2,s+1\}$, and for proximal steps of order $1+\alpha$, that is, $(\varphi,\beta)=(t^{1+\alpha},t^\alpha)$, they hold if and only if $\alpha\le1$.
\end{remark}

Unlike \eqref{eq:N4}, which concerns the sequence, the following condition involves only the decrease function $\varphi$ and the relative-error function $\beta$: there is a pair $(\mu_1,\mu_2)\in(0,1)\times(0,\infty)$ such that
\begin{equation}\label{eq:mu}
\limsup_{(u,t)\to(0,0)}\frac{\varphi^{-1}\big(\beta(u)t\big)}{\mu_1u+\mu_2t}\le1,
\end{equation}
where $u,t\ge0$ and $(u,t)\ne(0,0)$. It is the condition of \citet[Theorem~4]{li2026generalized}.

\begin{lemma}\label{lem:powers}
Let $\varphi(t)=t^r$ and $\beta(t)=t^s$ with $r\ge1$ and $s>0$. Then \eqref{eq:mu} holds for some $(\mu_1,\mu_2)\in(0,1)\times(0,\infty)$ if and only if $r\le s+1$. If $1<r\le s+1$, one can take $(\mu_1,\mu_2)=(\frac{r-1}r,\frac1r)$; if $r=1$, any $\mu_1\in(0,1)$ and $\mu_2=1$.
\end{lemma}

\begin{proof}{Proof.}
For $u,t\in[0,1]$ we have $\varphi^{-1}(\beta(u)t)=u^{s/r}t^{1/r}$. If $1<r\le s+1$, then $\frac sr\ge\frac{r-1}r$, so $u^{s/r}\le u^{(r-1)/r}$, and the weighted arithmetic--geometric mean inequality gives $u^{s/r}t^{1/r}\le\frac{r-1}ru+\frac1rt$. If $r=1$, then $u^st\le t\le\mu_1u+t$ for every $\mu_1\in(0,1)$. If $r>s+1$, let $t=u^{r-s}$. Then $\varphi^{-1}(\beta(u)t)=u$ and $\mu_1u+\mu_2t=u(\mu_1+\mu_2u^{r-s-1})$, so the quotient tends to $1/\mu_1>1$ as $u\downarrow0$.
\end{proof}

In the proof of the next theorem, condition \eqref{eq:N4} and the convexity of $\varphi$ are used only to bound the surrogates $e_{i-1}$ with $\ell(k-1)<i<\ell(k)$. For $m=0$ there are no such indices, so neither is needed.

\begin{theorem}[Convergence under the PLK condition]\label{thm:KLconv}
Let $\{(x_k,e_k)\}$ be a sequence satisfying \cref{ass:SD} with $\varphi$ convex and strictly increasing, let $\lev(f(x_0))$ be bounded, and let \eqref{eq:N4} hold. Let $\bar x \in \Omega	$ be an accumulation point of $\{x_k\}$, and let $f$ satisfy the PLK condition at $\bar x$, where $\varepsilon$, $\nu$, and $\vartheta$ are taken from \cref{def:KL}. Suppose also that there exists a pair $(\mu_1,\mu_2)\in(0,1)\times(0,\infty)$ for which \eqref{eq:mu} holds. Then $\sum_{k=0}^\infty\|x_{k+1}-x_k\|<\infty$, and $\{x_k\}$ converges to $\bar x\in\crit f$. Moreover, there is $C>0$ such that, for all large $k$,
\begin{equation}\label{eq:tail}
\|x_k-\bar x\|\le C\Big(\varphi^{-1}\Big(\frac{f(x_{\ell(k-2m-2)})-f(\bar x)}a\Big)+\vartheta\big(f(x_{\ell(k-m-1)})-f(\bar x)\big)\Big).
\end{equation}
\end{theorem}

\begin{proof}{Proof.}
By \cref{lem:SD,lem:basic}, $f(\bar x)=f^*$, $f(x_{\ell(k)})\downarrow f(\bar x)$, $e_k\to0$, and $\bar x\in\Omega\subset\crit f$. If $f(x_{\ell(k_0)})=f(\bar x)$ for some $k_0$, then $x_k=x_{k_0}$ for all $k\ge k_0$ by \cref{lem:const}, and all claims hold. We therefore assume that $f(x_{\ell(k)})>f(\bar x)$ for all $k$.

We first fix some constants. Choose $q\in(\mu_1,1)$. Since the $\limsup$ in \eqref{eq:mu} is less than $q/\mu_1$, there is $\bar t>0$ such that
\begin{equation}\label{eq:mu2}
\varphi^{-1}\big(\beta(u)t\big)\le q\,u+\frac{q\mu_2}{\mu_1}\,t, \ \forall \ u,t\in[0,\bar t].
\end{equation}
Let $D:=\frac{q\mu_2b}{\mu_1a}$. By \cref{lem:SD,lem:basic}, there is $K_0\ge\hat k+2m+2$ such that $f(x_{\ell(k)})-f(\bar x)<\nu$, $e_k\le\bar t$, and $\frac ba\vartheta(f(x_{\ell(k)})-f(\bar x))\le\bar t$ for all $k\ge K_0-2m-2$.

For every $k\ge m+1$, condition \eqref{eq:SD} at the index $\ell(k)-1\ge k-m-1$ and $f(x_{\ell(\ell(k)-1)})\le f(x_{\ell(k-m-1)})$ give
\begin{equation}\label{eq:xiPhi}
a\,\varphi(e_{\ell(k)-1})\le f(x_{\ell(k-m-1)})-f(x_{\ell(k)}).
\end{equation}
Let now $k\ge K_0$ with $x_{\ell(k)}\in\B(\bar x,\varepsilon)$. We claim that
\begin{equation}\label{eq:kl}
	\begin{aligned}
		\varphi^{-1}\Big(\frac{f(x_{\ell(k)})-f(x_{\ell(k+m+1)})}a\Big)
		\le q\,e_{\ell(k)-1}+D\Big(\vartheta\big(f(x_{\ell(k)})-f(\bar x)\big)-\vartheta\big(f(x_{\ell(k+m+1)})-f(\bar x)\big)\Big).
	\end{aligned}
\end{equation}
Since $f(x_{\ell(k)})\in(f(\bar x),f(\bar x)+\nu)$, the PLK inequality \eqref{eq:KLgen} at $x_{\ell(k)}$ and (A3) at the index $\ell(k)-1$ give $1\le\vartheta'(f(x_{\ell(k)})-f(\bar x))\|w_{\ell(k)}\|\le\vartheta'(f(x_{\ell(k)})-f(\bar x))\,b\,\beta(e_{\ell(k)-1})$. Hence, by the concavity of $\vartheta$,
\[
f(x_{\ell(k)})-f(x_{\ell(k+m+1)})\le b\,\beta(e_{\ell(k)-1})\Big(\vartheta\big(f(x_{\ell(k)})-f(\bar x)\big)-\vartheta\big(f(x_{\ell(k+m+1)})-f(\bar x)\big)\Big).
\]
The difference of the values of $\vartheta$ is at most $\vartheta(f(x_{\ell(k)})-f(\bar x))\le\frac ab\bar t$, and $e_{\ell(k)-1}\le\bar t$. Dividing by $a$ and applying \eqref{eq:mu2} yields \eqref{eq:kl}.

We now bound the sum of the $e_t$ between two consecutive indices $\ell(k-1)$ and $\ell(k)$. We show that, for all $k\ge K_0$,
\begin{equation}\label{eq:block}
\sum_{t=\ell(k-1)}^{\ell(k)-1}e_t\le(m+1)(1+\kappa_0)^m\,\varphi^{-1}\Big(\frac{f(x_{\ell(k-m-1)})-f(x_{\ell(k)})}a\Big),
\end{equation}
which is trivial if $\ell(k)=\ell(k-1)$. Let $\ell(k-1)<i<\ell(k)$. Since $i-1\ge\ell(k-1)\ge k-1-m$, we have $f(x_{\ell(i-1)})\le f(x_{\ell(k-m-1)})$, and \eqref{eq:SD} at the index $i-1$ gives
\[
a\,\varphi(e_{i-1})\le f(x_{\ell(i-1)})-f(x_i)\le\big(f(x_{\ell(k-m-1)})-f(x_{\ell(k)})\big)+\big(f(x_{\ell(k)})-f(x_i)\big),
\]
where both terms on the right are nonnegative. Since $\varphi^{-1}$ is subadditive, \eqref{eq:N4} gives
\[
e_{i-1}\le\varphi^{-1}\Big(\frac{f(x_{\ell(k-m-1)})-f(x_{\ell(k)})}a\Big)+\kappa_0\sum_{t=i}^{\ell(k)-1}e_t ,
\]
and by \eqref{eq:xiPhi} this inequality also holds for $i=\ell(k)$, with an empty sum. Using it with $i=\ell(k)-n+1$ for the term $e_{\ell(k)-n}$, we obtain by induction on $n$ that, for $1\le n\le\ell(k)-\ell(k-1)$,
\[
\sum_{t=\ell(k)-n}^{\ell(k)-1}e_t\le n(1+\kappa_0)^{n-1}\varphi^{-1}\Big(\frac{f(x_{\ell(k-m-1)})-f(x_{\ell(k)})}a\Big).
\]
Since $\ell(k)-\ell(k-1)\le m+1$, this proves \eqref{eq:block}.

These estimates yield a bound on the path length. Let $K\ge K_0+m+1$ and $N\ge K$, and suppose that $x_{\ell(j)}\in\B(\bar x,\varepsilon)$ for all $j\in\{K-m-1,\dots,N\}$. We show that
\begin{equation}\label{eq:pathbound}
\sum_{t=\ell(K)}^{\ell(N+1)-1}e_t\le C_1\Big(\varphi^{-1}\Big(\frac{f(x_{\ell(K-2m-2)})-f(\bar x)}a\Big)+\vartheta\big(f(x_{\ell(K-m-1)})-f(\bar x)\big)\Big),
\end{equation}
where $C_1:=(m+1)^2(1+\kappa_0)^m\max\{q,D\}/(1-q)$. We sum \eqref{eq:kl} over $k=K-m-1,\dots,N-m$. By \eqref{eq:xiPhi}, each $e_{\ell(k)-1}$ on the right is at most the left-hand side of \eqref{eq:kl} with $k$ replaced by $k-m-1$. For $k\ge K$ these bounds also occur on the left, and for each of the at most $m+1$ indices $k\le K-1$ the bound is at most $\varphi^{-1}((f(x_{\ell(K-2m-2)})-f(\bar x))/a)$. Moreover, since $\vartheta(f(x_{\ell(k)})-f(\bar x))$ is nonnegative and nonincreasing in $k$, the differences of the values of $\vartheta$ add up to at most $\sum_{k=K-m-1}^{K-1}\vartheta(f(x_{\ell(k)})-f(\bar x))\le(m+1)\vartheta(f(x_{\ell(K-m-1)})-f(\bar x))$. Hence
\begin{equation*}
	\begin{aligned}
		&(1-q)\sum_{k=K-m-1}^{N-m}\varphi^{-1}\Big(\frac{f(x_{\ell(k)})-f(x_{\ell(k+m+1)})}a\Big)\\
		&\le(m+1)\Big(q\,\varphi^{-1}\Big(\frac{f(x_{\ell(K-2m-2)})-f(\bar x)}a\Big)+D\,\vartheta\big(f(x_{\ell(K-m-1)})-f(\bar x)\big)\Big).
	\end{aligned}
\end{equation*}
Finally, since $\ell$ is nondecreasing, the sum on the left of \eqref{eq:pathbound} splits into the sums in \eqref{eq:block} for $k=K+1,\dots,N+1$. By \eqref{eq:block}, it is at most $(m+1)(1+\kappa_0)^m$ times the sum in the last inequality, and \eqref{eq:pathbound} follows.

Next, we show that the iterates $x_{\ell(j)}$ stay in the ball $\B(\bar x,\varepsilon)$ from some index on. The right-hand side of \eqref{eq:pathbound} tends to $0$ as $K\to\infty$, because $f(x_{\ell(k)})\to f(\bar x)$, $\varphi^{-1}(y)\to0$ as $y\downarrow0$, and $\vartheta$ is continuous with $\vartheta(0)=0$. Since $\bar x$ is an accumulation point and $e_t\to0$, by (A2) there is $K\ge K_0+m+1$ such that $\|x_t-\bar x\|<\varepsilon/3$ for $t\in\{K-2m-1,\dots,K\}$ and the right-hand side of \eqref{eq:pathbound} is less than $\varepsilon/(3c)$. We show by induction on $N\ge K$ that $x_{\ell(j)}\in\B(\bar x,\varepsilon)$ for all $j\in\{K-m-1,\dots,N\}$. For $N=K$ this holds because $\ell(j)\in\{K-2m-1,\dots,K\}$ for these $j$. If it holds for some $N\ge K$, then \eqref{eq:pathbound} and (A2) give
\[
\|x_{\ell(N+1)}-\bar x\|\le\|x_{\ell(K)}-\bar x\|+c\sum_{t=\ell(K)}^{\ell(N+1)-1}e_t<\frac\varepsilon3+\frac\varepsilon3<\varepsilon .
\]
Consequently, \eqref{eq:pathbound} holds for every $N\ge K$. Since $\ell(N)\to\infty$, we obtain $\sum_{t\ge\ell(K)}e_t<\infty$, and (A2) gives $\sum_k\|x_{k+1}-x_k\|<\infty$. Thus $\{x_k\}$ is a Cauchy sequence, and its limit is its accumulation point $\bar x$.

Finally, we prove \eqref{eq:tail}. By the induction above, $x_{\ell(j)}\in\B(\bar x,\varepsilon)$ for all $j\ge K-m-1$. Hence, for every $k\ge K$, \eqref{eq:pathbound} holds with $K$ replaced by $k$ and for all $N\ge k$, so $\sum_{t\ge\ell(k)}e_t$ is at most the right-hand side of \eqref{eq:pathbound} with $K$ replaced by $k$. Since $\ell(k)\le k$, (A2) gives $\|x_k-\bar x\|\le c\sum_{t\ge k}e_t\le c\sum_{t\ge\ell(k)}e_t$, and \eqref{eq:tail} follows with $C:=cC_1$.
\end{proof}

Next we derive superlinear rates for a general desingularizing function, which \citet[Theorem~5]{li2026generalized} obtain in the monotone case. For $\vartheta$ as in \cref{thm:KLconv}, define $\varpi,\chi:\R_+\to[0,+\infty]$ by $\varpi(0):=0$ and
\[
\varpi(t):=\sup\Big\{u\in(0,\nu)\;\Big|\;\vartheta'(u)\ge\frac1{b\,\beta(t)}\Big\}\quad(t>0),\qquad \chi(t):=\varphi^{-1}\Big(\frac{\varpi(t)}a\Big),
\]
with $\sup\emptyset:=0$, $1/0:=+\infty$, and $\varphi^{-1}(+\infty):=+\infty$. Since $\vartheta'$ is nonincreasing and $\beta$ is nondecreasing, $\varpi$ and $\chi$ are nondecreasing. By construction, if $u\in(0,\nu)$ and $\vartheta'(u)\,b\,\beta(t)\ge1$, then $u\le\varpi(t)$.

\begin{theorem}[Convergence rates under the PLK condition]\label{thm:KLsuper}
Let the assumptions of \cref{thm:KLconv} hold, and suppose that $\lim_{t\downarrow0}\chi(t)/t=0$. Then $\{x_k\}$ converges to $\bar x$, and there are $C>0$ and $K\in\N$ such that the following hold for all $k\ge K$.
\begin{enumerate}[label=\textup{(\roman*)}]
  \item $f(x_{\ell(k)})-f(\bar x)\le\varpi(e_{\ell(k)-1})$ and $e_{\ell(k+m+1)-1}\le\chi(e_{\ell(k)-1})$.
  \item $\|x_k-\bar x\|\le C\chi\big(\max_{k-m\le j\le k}e_{\ell(j)-1}\big)$ and $\max_{k+1\le j\le k+m+1}e_{\ell(j)-1}\le\chi\big(\max_{k-m\le j\le k}e_{\ell(j)-1}\big)$. In particular, $\{x_k\}$ converges $(m+1)$-step R-superlinearly to $\bar x$.
  \item If there is $\hat c>0$ such that $e_k\le\hat c\|x_{k+1}-x_k\|$ for all large $k$, then
  \[
  \|x_k-\bar x\|\le C\chi\Big(2\hat c\max_{k-2m-1\le i\le k-1}\|x_i-\bar x\|\Big).
  \]
  \item If there are a set $\Xi$ with $\bar x\in\Xi$ and $\lambda>0$ such that $e_k\le\lambda\dist(x_k,\Xi)$ for all large $k$, then
  \[
  \|x_k-\bar x\|\le C\chi\Big(\lambda\max_{k-2m-1\le i\le k-1}\|x_i-\bar x\|\Big).
  \]
\end{enumerate}
\end{theorem}

\begin{proof}{Proof.}
By \cref{thm:KLconv}, \cref{lem:SD,lem:basic}, $x_k\to\bar x$, $f(x_{\ell(k)})\downarrow f(\bar x)$, and $e_k\to0$. We may assume that $f(x_{\ell(k)})>f(\bar x)$ for all $k$; otherwise $x_k=\bar x$ and $e_k=0$ for all large $k$ by \cref{lem:const} and its proof, and all claims hold trivially.

We first prove (i). Choose $K_1\ge m+1$ such that $x_{\ell(k)}\in\B(\bar x,\varepsilon)$ and $f(x_{\ell(k)})-f(\bar x)<\nu$ for all $k\ge K_1$. For such $k$, the PLK inequality \eqref{eq:KLgen} at $x_{\ell(k)}$ and (A3) at the index $\ell(k)-1$ give $1\le\vartheta'(f(x_{\ell(k)})-f(\bar x))\|w_{\ell(k)}\|\le\vartheta'(f(x_{\ell(k)})-f(\bar x))\,b\,\beta(e_{\ell(k)-1})$. Hence $f(x_{\ell(k)})-f(\bar x)\le\varpi(e_{\ell(k)-1})$, and therefore for all $k\ge K_1$,
\begin{equation}\label{eq:chi}
\varphi^{-1}\Big(\frac{f(x_{\ell(k)})-f(\bar x)}a\Big)\le\chi(e_{\ell(k)-1}).
\end{equation}
By \eqref{eq:xiPhi} at the index $k+m+1$, $a\varphi(e_{\ell(k+m+1)-1})\le f(x_{\ell(k)})-f(\bar x)$, so \eqref{eq:chi} gives $e_{\ell(k+m+1)-1}\le\chi(e_{\ell(k)-1})$. This proves (i).

Next, choose $\bar t>0$ with $\chi(t)\le t/2$ for $t\in[0,\bar t]$, and $K_2\ge K_1$ with $e_{\ell(k)-1}\le\bar t$ for all $k\ge K_2$. For $n\ge K_2$, (i) gives $e_{\ell(n+m+1)-1}\le e_{\ell(n)-1}/2$, hence $\sum_{i\ge0}e_{\ell(n+i(m+1))-1}\le2e_{\ell(n)-1}$. Let $k\ge K_2+m$. Every $n>k$ can be written as $n=n_0+i(m+1)$ with $n_0\in\{k+1,\dots,k+m+1\}$ and $i\in\N$. Using (i) once more for $e_{\ell(n_0)-1}$,
\[
\sum_{n>k}e_{\ell(n)-1}\le2\sum_{n_0=k+1}^{k+m+1}e_{\ell(n_0)-1}\le2\sum_{j=k-m}^{k}\chi(e_{\ell(j)-1})\le2(m+1)\,\chi\Big(\max_{k-m\le j\le k}e_{\ell(j)-1}\Big).
\]
Since $\chi(e_{\ell(j)-1})\le e_{\ell(j)-1}/2$ for $j\ge K_2$, it follows that
\begin{align*}
\sum_{j\ge k-m}\chi(e_{\ell(j)-1}) \le(m+1)\,\chi\Big(\max_{k-m\le j\le k}e_{\ell(j)-1}\Big)+\frac12\sum_{j>k}e_{\ell(j)-1}
\le2(m+1)\,\chi\Big(\max_{k-m\le j\le k}e_{\ell(j)-1}\Big).
\end{align*}

We now prove (ii). The derivation of \eqref{eq:block} in the proof of \cref{thm:KLconv} uses only \eqref{eq:SD}, \eqref{eq:N4}, and the subadditivity of $\varphi^{-1}$. Hence, enlarging $K_2$ if necessary, \eqref{eq:block} and \eqref{eq:chi} at the index $n-m-1$ give, for all $n>K_2+m$,
\begin{align*}
\sum_{t=\ell(n-1)}^{\ell(n)-1}e_t \le(m+1)(1+\kappa_0)^m\,\varphi^{-1}\Big(\frac{f(x_{\ell(n-m-1)})-f(\bar x)}a\Big)
\le(m+1)(1+\kappa_0)^m\,\chi(e_{\ell(n-m-1)-1}).
\end{align*}
Let $k\ge K_2+m$. Since $\ell$ is nondecreasing and $\ell(n)\to\infty$, summing over $n>k$ and using the bound above gives
\[
\sum_{t\ge\ell(k)}e_t\le(m+1)(1+\kappa_0)^m\sum_{j\ge k-m}\chi(e_{\ell(j)-1})\le2(m+1)^2(1+\kappa_0)^m\chi\Big(\max_{k-m\le j\le k}e_{\ell(j)-1}\Big).
\]
As $\ell(k)\le k$, (A2) gives $\|x_k-\bar x\|\le\sum_{t\ge k}\|x_{t+1}-x_t\|\le c\sum_{t\ge\ell(k)}e_t$, which yields the first inequality in (ii) with $C:=2c(m+1)^2(1+\kappa_0)^m$. For $j\in\{k+1,\dots,k+m+1\}$, (i) and the monotonicity of $\chi$ give $e_{\ell(j)-1}\le\chi(e_{\ell(j-m-1)-1})\le\chi(\max_{k-m\le i\le k}e_{\ell(i)-1})$, which is the second inequality in (ii). Both inequalities in (ii) are now proved and it remains to show that $\{x_k\}$ converges $(m+1)$-step R-superlinearly. Let $B_k:=C\chi\Big(\max_{k-m\le j\le k}e_{\ell(j)-1}\Big)$, 
so that $\|x_k-\bar x\|\le B_k$ by the first inequality in (ii). By \eqref{eq:chi}, $B_k>0$, and $B_k\to0$, since $e_k\to0$ and $\chi(t)\to0$ as $t\downarrow0$. By the second inequality in (ii) and the monotonicity of $\chi$,
\[
B_{k+m+1}=C\chi\Big(\max_{k+1\le j\le k+m+1}e_{\ell(j)-1}\Big)\le C\chi\Big(\chi\Big(\max_{k-m\le j\le k}e_{\ell(j)-1}\Big)\Big)=C\chi(B_k/C).
\]
Since $\chi(t)/t\to0$ as $t\downarrow0$, we obtain $B_{k+m+1}/B_k\to0$.

Finally, we prove (iii) and (iv). For $j\in\{k-m,\dots,k\}$ we have $\ell(j)-1\in\{k-2m-1,\dots,k-1\}$. Under the assumption of (iii), $e_{\ell(j)-1}\le\hat c\|x_{\ell(j)}-x_{\ell(j)-1}\|\le\hat c(\|x_{\ell(j)}-\bar x\|+\|x_{\ell(j)-1}-\bar x\|)\le2\hat c\max_{k-2m-1\le i\le k}\|x_i-\bar x\|$ for large $k$, and (ii) gives
\[
\|x_k-\bar x\|\le C\chi\Big(2\hat c\max_{k-2m-1\le i\le k}\|x_i-\bar x\|\Big).
\]
Choose $\hat t>0$ with $C\chi(2\hat ct)<t$ for $t\in(0,\hat t]$, and let $k$ be so large that $\|x_i-\bar x\|\le\hat t$ for $i\ge k-2m-1$. If $\|x_k-\bar x\|>\max_{k-2m-1\le i\le k-1}\|x_i-\bar x\|$, then the maximum in the last display equals $\|x_k-\bar x\|>0$, and the display gives $\|x_k-\bar x\|\le C\chi(2\hat c\|x_k-\bar x\|)<\|x_k-\bar x\|$, which is impossible. Hence the maximum in the last display is attained at an index $i\le k-1$, and (iii) follows. Under the assumption of (iv), $\bar x\in\Xi$ gives $e_{\ell(j)-1}\le\lambda\dist(x_{\ell(j)-1},\Xi)\le\lambda\|x_{\ell(j)-1}-\bar x\|$ for large $k$, so $\max_{k-m\le j\le k}e_{\ell(j)-1}\le\lambda\max_{k-2m-1\le i\le k-1}\|x_i-\bar x\|$, and (iv) follows from (ii).
\end{proof}

\begin{remark}\label{rem:KLsuper}
For $m=0$ we have $\ell(k)=k$, and (i) and (ii) read $e_k\le\chi(e_{k-1})$ and $\|x_k-\bar x\|\le C\chi(e_{k-1})$. These are the estimates in the proof of \citet[Theorem~5]{li2026generalized}, and (iii) and (iv) are the estimates (37) and (39) of that theorem. That theorem states superlinear rates only under the conditions in (iii) and (iv), whereas (ii) gives R-superlinear convergence without them, for every $m$. For $m\ge1$, (i) and (ii) are $(m+1)$-step estimates, and (iii) and (iv) compare $\|x_k-\bar x\|$ with the largest distance among the previous $2m+1$ iterates. For $\varphi(t)=t^r$, $\beta(t)=t^s$, and $\vartheta(t)=\kappa t^{1-\theta}$ with $\theta\in(0,1)$, the function $\chi$ is a constant multiple of $t^{s/(r\theta)}$ near $0$. Hence $\chi(t)/t\to0$ if and only if $\theta<\frac sr$, and (ii) gives the order $\frac s{r\theta}$ of \cref{thm:KLrate}(ii).
\end{remark}

Next we take $\varphi(t)=t^r$, $\beta(t)=t^s$, and $\vartheta(t)=\kappa t^{1-\theta}$, that is, $f$ satisfies the PLK condition with exponent $\theta\in[0,1)$. 

\begin{lemma}\label{lem:seq}
Let $\{u_i\}\subset\R_+$ be nonincreasing, and suppose that $u_i^\omega\le C(u_{i-1}-u_i)$ for all $i\ge1$, with $\omega>1$ and $C>0$. Then there is $c_0>0$ such that $u_i\le(c_0 i)^{-1/(\omega-1)}$ for all $i\ge1$.
\end{lemma}

\begin{proof}{Proof.}
If $u_{i}=0$ for some $i$, then $u_j=0$ for all $j\ge i$, so it suffices to consider indices with $u_i>0$. Fix $i\ge1$ with $u_i>0$. If $u_i^{-\omega}\le2u_{i-1}^{-\omega}$, then
\begin{align*}
1 \le C(u_{i-1}-u_i)u_i^{-\omega}\le2C(u_{i-1}-u_i)u_{i-1}^{-\omega}
\le2C\int_{u_i}^{u_{i-1}}t^{-\omega}\,dt=\frac{2C}{\omega-1}\big(u_i^{1-\omega}-u_{i-1}^{1-\omega}\big).
\end{align*}
Otherwise $u_i<2^{-1/\omega}u_{i-1}$, and $u_i^{1-\omega}-u_{i-1}^{1-\omega}\ge(2^{(\omega-1)/\omega}-1)u_{i-1}^{1-\omega}\ge(2^{(\omega-1)/\omega}-1)u_0^{1-\omega}$. In both cases $u_i^{1-\omega}-u_{i-1}^{1-\omega}\ge c_0:=\min\{\frac{\omega-1}{2C},(2^{(\omega-1)/\omega}-1)u_0^{1-\omega}\}>0$ (if $u_0=0$ there is nothing to prove). Summing gives $u_i^{1-\omega}\ge c_0 i$.
\end{proof}

\begin{theorem}[Rates under the PLK condition with exponent $\theta$]\label{thm:KLrate}
Let $\{(x_k,e_k)\}$ be a sequence satisfying \cref{ass:SD} with $\varphi(t)=t^r$ and $\beta(t)=t^s$, where $s>0$ and $1\le r\le s+1$, let $\lev(f(x_0))$ be bounded, and let \eqref{eq:N4} hold. Let $\bar x$ be an accumulation point of $\{x_k\}$, and let $f$ satisfy the PLK condition with exponent $\theta\in[0,1)$ at $\bar x$. Then $\{x_k\}$ converges to $\bar x$, and the following hold.
\begin{enumerate}[label=\textup{(\roman*)}]
  \item If $\theta=0$, then $x_k=\bar x$ for all large $k$.
  \item If $0<\theta<\frac sr$, then $\{f(x_{\ell(k)})-f(\bar x)\}$ converges $(m+1)$-step Q-superlinearly and $\{x_k\}$ converges $(m+1)$-step R-superlinearly, both with order $\frac s{r\theta}$.
  \item If $\theta=\frac sr$, then $\{f(x_{\ell(k)})-f(\bar x)\}$ and $\{x_k\}$ converge R-linearly.
  \item If $\theta>\frac sr$, there is $C>0$ such that $f(x_{\ell(k)})-f(\bar x)\le C\,k^{-\frac s{r\theta-s}}$ and $\|x_k-\bar x\|\le C\,k^{-\frac{s(1-\theta)}{r\theta-s}}$ for all large $k$.
\end{enumerate}
\end{theorem}

\begin{proof}{Proof.}
The function $\varphi$ is convex and strictly increasing because $r\ge1$, and \eqref{eq:mu} holds by \cref{lem:powers}. By \cref{thm:KLconv} and \eqref{eq:tail} with $\vartheta(t)=\kappa t^{1-\theta}$, $\{x_k\}$ converges to $\bar x$, and for some $C_1>0$ and all large $k$,
\begin{equation}\label{eq:tailpow}
\|x_k-\bar x\|\le C_1\Big(\big(f(x_{\ell(k-2m-2)})-f(\bar x)\big)^{1/r}+\big(f(x_{\ell(k-m-1)})-f(\bar x)\big)^{1-\theta}\Big).
\end{equation}
Since $x_{\ell(k)}\to\bar x$ and, by \cref{lem:basic,lem:SD}, $f(x_{\ell(k)})\to f(\bar x)$ and $e_k\to0$, there is $K$ such that $x_{\ell(k)}\in\B(\bar x,\varepsilon)$, $f(x_{\ell(k)})-f(\bar x)<\nu$, and $\kappa(1-\theta)b\,e_{\ell(k)-1}^s<1$ for all $k\ge K$. Let $k\ge K+m+1$. If $f(x_{\ell(k)})>f(\bar x)$, then \eqref{eq:KLgen} with $\vartheta(t)=\kappa t^{1-\theta}$ at $x_{\ell(k)}$ and (A3) give
\begin{equation}\label{eq:valKL}
\big(f(x_{\ell(k)})-f(\bar x)\big)^\theta\le\kappa(1-\theta)\|w_{\ell(k)}\|\le\kappa(1-\theta)b\,e_{\ell(k)-1}^s .
\end{equation}

(i) If $\theta=0$, \eqref{eq:valKL} reads $1\le\kappa b\,e_{\ell(k)-1}^s$, which is impossible. Hence $f(x_{\ell(k)})=f(\bar x)$ for $k\ge K+m+1$, and \cref{lem:const} gives $x_k=x_{K+m+1}$ for all $k\ge K+m+1$; this point is the limit $\bar x$.

For $\theta>0$, \eqref{eq:valKL} raised to the power $\frac rs$ and \eqref{eq:xiPhi} give, with $C_3:=(\kappa(1-\theta)b)^{r/s}/a$,
\begin{equation}\label{eq:GLLrec}
\big(f(x_{\ell(k)})-f(\bar x)\big)^{r\theta/s}\le C_3\big(f(x_{\ell(k-m-1)})-f(x_{\ell(k)})\big), \ \forall \ k\ge K+m+1,
\end{equation}
which holds trivially if $f(x_{\ell(k)})=f(\bar x)$.

(ii) If $0<\theta<\frac sr$, then \eqref{eq:GLLrec} gives $f(x_{\ell(k)})-f(\bar x)\le\big(C_3(f(x_{\ell(k-m-1)})-f(\bar x))\big)^{s/(r\theta)}$, where $\frac s{r\theta}>1$; this is the first claim. Raising this inequality to the powers $\frac1r$ and $1-\theta$, we see that each of the two terms in the parentheses in \eqref{eq:tailpow} is at most a constant times the $\frac s{r\theta}$-th power of the same term with $k$ replaced by $k-m-1$. Let $B_k$ denote the right-hand side of \eqref{eq:tailpow}. Since $u^{s/(r\theta)}+v^{s/(r\theta)}\le(u+v)^{s/(r\theta)}$ for $u,v\ge0$, we get $B_k\le C'B_{k-m-1}^{s/(r\theta)}$ for some $C'>0$ and all large $k$, and $B_k\to0$. If $B_k>0$ for all large $k$, then $B_{k+m+1}/B_k\le C'B_k^{s/(r\theta)-1}\to0$, since $\frac s{r\theta}>1$. Otherwise $x_k=\bar x$ for all large $k$ by \cref{lem:const}, and the claim is trivial. This proves the second claim.

(iii) If $\theta=\frac sr$, \eqref{eq:GLLrec} rearranges to $f(x_{\ell(k)})-f(\bar x)\le\frac{C_3}{1+C_3}\big(f(x_{\ell(k-m-1)})-f(\bar x)\big)$. Writing $k=K+m+1+i(m+1)+t$ with $i\in\N$ and $t\in\{0,\dots,m\}$, we get $f(x_{\ell(k)})-f(\bar x)\le(\frac{C_3}{1+C_3})^i\big(f(x_{\ell(K+m+1)})-f(\bar x)\big)$, so $\{f(x_{\ell(k)})-f(\bar x)\}$ converges R-linearly with factor $(\frac{C_3}{1+C_3})^{1/(m+1)}$. By \eqref{eq:tailpow}, $\{x_k\}$ converges R-linearly.

(iv) If $\theta>\frac sr$, then, by \eqref{eq:GLLrec}, the values $f(x_{\ell(k)})-f(\bar x)$ with $k=K+m+1+i(m+1)$, $i\in\N$, form a nonincreasing sequence that satisfies the assumption of \cref{lem:seq} with $\omega=\frac{r\theta}s>1$ and $C=C_3$. For $k\ge K+2m+2$, let $i:=\lfloor(k-K-m-1)/(m+1)\rfloor\ge1$; then $f(x_{\ell(k)})-f(\bar x)\le(c_0i)^{-s/(r\theta-s)}$, and $i\ge(k-K-m-1)/(2(m+1))$ gives $f(x_{\ell(k)})-f(\bar x)\le C_0k^{-s/(r\theta-s)}$ for some $C_0>0$ and all large $k$. Since $\theta>\frac sr\ge\frac{r-1}r$, that is, $1-\theta<\frac1r$, the second term in \eqref{eq:tailpow} dominates, and $\|x_k-\bar x\|\le C_2k^{-s(1-\theta)/(r\theta-s)}$ for some $C_2>0$ and all large $k$. Hence (iv) holds with $C:=\max\{C_0,C_2\}$.
\end{proof}

\begin{remark}\label{rem:Pan}
We compare \cref{thm:KLconv,thm:KLrate} with the analyses of \citet{qian2023convergence,qian2025gll} in three respects.
	\begin{enumerate}[label=\textup{(\roman*)}]
		\item \emph{Decrease function, relative-error function, and surrogate.} The analyses of \citet{qian2023convergence,qian2025gll} concern $\varphi(t)=t^2$, $\beta(t)=t$, and $e_k=\|x_{k+1}-x_k\|$, whereas \cref{thm:KLconv,thm:KLrate} allow general $\varphi$ and $\beta$, for instance $\varphi(t)=t^r$ and $\beta(t)=t^s$ with $r\le s+1$.
		\item \emph{Assumptions for convergence of the iterates.} \citet{qian2023convergence} assume that $f$ satisfies the PLK condition at every point of $\operatorname{dom}\partial f$ and impose conditions on the objective values along the iterates, which hold, for instance, for weakly convex functions with a small modulus. \Cref{thm:KLconv} needs the PLK condition only at $\bar x$, and, as in \citet{qian2025gll}, it replaces the conditions on the objective values by a gap condition, which holds for prox-regular functions (\cref{lem:N4}(b)). 
		\item \emph{Rates under the PLK condition with exponent $\theta$.} Under conditions on the objective values \citep{qian2023convergence} or the gap condition \citep{qian2025gll}, these works obtain linear convergence for the PLK exponent $\theta\in(0,\frac12]$ and sublinear convergence for $\theta\in(\frac12,1)$. \Cref{thm:KLrate} recovers these rates and, in addition, gives $(m+1)$-step superlinear convergence for $\theta\in(0,\frac12)$. For monotone methods, that is, for $m=0$, \citet[Theorems~2 and~3]{bento2025convergence} showed that the convergence is finite or superlinear in this case; \cref{thm:KLrate}(ii) gives the order $\frac1{2\theta}$ and covers $m\ge1$. By \citet[Theorem~7]{bento2025convergence}, the PLK exponent $\theta$ cannot lie in $(0,\frac12)$ at local minimizers of $g-h$ with $g$ of class $C^{1,1}$ and $h$ real-valued and convex, whereas for $\varphi(t)=t^3$ and $\beta(t)=t^2$, the range $0<\theta<\frac23$ in \cref{thm:KLrate}(ii) contains $\theta=\frac12$. 
	\end{enumerate}
\end{remark}

\section{Conclusion}\label{sec:conclusion}

In this paper, we extended the convergence framework of \citet{li2026generalized} based on generalized metric subregularity to GLL type nonmonotone descent methods and a general relative-error function. Since the rate argument based on generalized metric subregularity does not use objective values, nonmonotonicity affects only the basic properties of the sequence, and, as in \citet{li2026generalized}, no sufficient decrease is needed. As a result, the local rate is a one-step rate independent of the memory, whereas analyses that control the steps through the objective values give $(m+1)$-step rates. Under the PLK condition, we established convergence of the iterates and their rates, assuming in addition a sufficient decrease condition and a gap condition that holds for a broad class of commonly used functions. For a general desingularizing function, we obtained $(m+1)$-step superlinear convergence without bounding the surrogates by the distance to the target set, and for the PLK condition with exponent $\theta$, we obtained explicit superlinear, linear, and sublinear rates. In particular, for a quadratic decrease and a linear relative error, the iterates converge $(m+1)$-step superlinearly for the PLK exponent $\theta\in(0,\frac12)$, whereas the analyses of \citet{qian2023convergence,qian2025gll} give at most linear convergence.

Several potential research topics will be the subject of our future work. First, although we provided a convergence framework for sequences satisfying our assumptions, we did not develop a specific algorithm. Designing nonmonotone algorithms that satisfy these assumptions, for instance high-order regularized Newton methods combined with the GLL nonmonotone line search, and testing their numerical performance are left for future work. Second, we considered only the GLL nonmonotone line search and not the nonmonotone line
search of \citet{zhang2004nonmonotone}. Since our analysis relies on the iterates $x_{\ell(k)}$ that attain the largest of the recent objective values, extending it to ZH type methods requires a different treatment of the objective values.

\bibliographystyle{abbrvnat}
\bibliography{references}

\typeout{get arXiv to do 4 passes: Label(s) may have changed. Rerun}
\end{document}